\documentclass[reqno,A4paper,11pt]{amsart}

\usepackage{amsmath}
\usepackage{amssymb}
\usepackage{amsthm}
\usepackage{enumerate}
\usepackage{mathrsfs} 
\usepackage{amsfonts} 
\usepackage{relsize}
\usepackage{bbm}

\theoremstyle{plain}
\newtheorem{theorem}{Theorem}[section]

\theoremstyle{definition}
\newtheorem{definition}{Definition}[section]
\newtheorem{remark}{\textit{Remark}}[section]
\newtheorem{example}{\textit{Example}}[section]
\newtheorem*{acknowledgement}{\textup{Acknowledgement}}
\numberwithin{equation}{section}

\makeatletter
\@namedef{subjclassname@2020}{\textup{2020} Mathematics Subject Classification}
\makeatother

\begin{document}
	
\title[Statistical convergence of sequence of metric valued measurable functions]%
{On various modes of convergence of sequences of metric space valued measurable functions}
\author[P. Malik \and S. Das]%
{\textbf{Prasanta Malik$^{*}$ \and Saikat Das}}
	
\newcommand{\acr}{\newline\indent}
	
\address{Department of Mathematics, The University of Burdwan, Golapbag, Burdwan-713104, West Bengal, India.} 
\email{pmjupm@yahoo.co.in\acr 
ORCID iD: https://orcid.org/0000-0003-4987-3411}
	
\address{Department of Mathematics, The University of Burdwan, Golapbag, Burdwan-713104, West Bengal, India.} 
\email{dassaikatsayhi@gmail.com\acr 
ORCID iD: https://orcid.org/0009-0007-7412-9244}
	
\subjclass[2020]{Primary: 40A35, 28A20; Secondary: 40A30}
\keywords{statistical convergence almost every where, statistical Egorov's theorem, almost equi-statistical convergence, statistical almost uniform convergence.\\
$\textit{*Corresponding author}$}
	
\begin{abstract}
This paper concern about various modes of convergence of sequences of a metric space valued functions instead of only real or complex valued functions. In this paper, we first introduce and study the notions of statistical convergence almost everywhere and statistical convergence in measure of sequences of a metric space valued functions. We find that for sequences of metric space valued functions on a finite measure space, statistical convergent almost everywhere implies statistical convergence in measure and the converse holds under certain additional condition. We also present statistical version of Riesz-Weyl theorem and Egorov theorem for sequences of metric space valued functions. Finally we introduce the notions of statistical almost uniform convergence and almost equi-statistical convergence and study their interrelationship.
\end{abstract}
	
\maketitle
	
\section{\textbf{Introduction and background}}

The concept of statistical convergence was introduced under the name \textit{``almost convergence"} by Zygmund \cite{Zygmund} in a monograph in the year 1935. After few years, H. Fast \cite{Fa} and H. Steinhaus \cite{Sten} independently presented the notion of statistical convergence of sequences of real numbers based on the idea of natural density and this new concept naturally extends the usual notion of convergence of sequences in classical analysis. Several generalizations and many applications of this notion had been done after the works of Schoenberg \cite{Sc}, Salat \cite{Sl}, Fridy \cite{Fr1}. For more works in this direction one can see \cite{Fr2, Fr3, Connor1, Connor2, Ko, Mur}.

On the other hand, in measure theory the study of different modes of convergence, namely convergence almost everywhere \cite{Lebesgue}, convergence in measure \cite{Riesz} and almost uniform convergence \cite{Egorov} of sequences of functions has great importance. But in those studies mainly real or complex valued functions were considered. Recently Balcerzak et al. \cite{Balcerzak}, using the notion of natural density extended the notions of pointwise convergence, uniform convergence and convergence in measure to statistical pointwise convergence, statistical uniform convergence and statistical convergence in measure of sequences of real valued functions. In the same paper the authors introduced the notion of equi-statistical convergence and presented a statistical version of Egorov Theorem of sequences of real valued measurable functions. For more works in this line one can see \cite{Bilalov, Sadigova, Tunc} etc. 

In this paper, we introduce various modes of convergence of sequences of metric space valued functions instead of only real or complex valued functions. Here we introduce the notions of statistical convergence almost everywhere and statistical convergence in measure for sequences of metric space valued functions and study their relationship. Here we establish statistical version of Riesz-Weyl Theorem and Egorov Theorem for sequences of metric spaces valued functions. Naturally these results extend all the earlier related results including the related results in \cite{Balcerzak}. In the last section of this paper, we introduce and study the notions of almost equi-statistical convergence and statistical almost uniform convergence for sequences of metric space valued functions, which extend the notions of almost uniform convergence and equi-statistical convergence.
	

\section{\textbf{Preliminaries}}

In this section, we recall some basic definitions and notations which are required in our study.
Throughout the paper $\mathbb{R}, ~\mathbb{Q}^{+}$ and $\mathbb{N}$ respectively denote the sets of all real numbers, all positive rational numbers and all natural numbers. 

\begin{definition} \cite{Fr1, Sl}
Let $\mathcal{A}$ be a subset of $\mathbb{N}$. For each $n \in \mathbb{N}$, let $d_{n}(\mathcal{A}) = Card(\mathcal{A} \cap \{1, 2, \dots, n\})/n$, called the $n^{th}$ partial density of $\mathcal{A}$. We say that, the set $\mathcal{A}$ has natural density $d(\mathcal{A})$ if $\displaystyle{\lim_{n\rightarrow \infty}}d_{n}(\mathcal{A})$ exists and
$d(\mathcal{A}) = \displaystyle{\lim_{n\rightarrow \infty}} d_{n}(\mathcal{A})$.
\end{definition}

\begin{definition} \cite{Fr1}
A sequence $\{x_{n}\}_{n\in\mathbb{N}}$ in a metric space $(\mathcal{X},\rho)$ is said to be statistically convergent to $x \in \mathcal{X}$, if for every $\epsilon > 0, ~d(\{n \in \mathbb{N}: \rho(x_{n},x) \geq \epsilon\}) = 0$.

In this case, we write $x_{n} \stackrel{st}{\longrightarrow} x$.
\end{definition}
 
A subsequence $\{x_{n_{k}}\}_{k\in\mathbb{N}}$ of a sequence $\{x_{n}\}_{n\in\mathbb{N}}$ is said to be statistically dense, if $d(\{n_{1} < n_{2} < \ldots\}) = 1$. 

\begin{theorem} \label{Theorem2.1} \cite{Fr1}
A sequence $\{x_{n}\}_{n\in\mathbb{N}}$ in a metric space $(\mathcal{X},\rho)$ is statistically convergent to $x ~(\in \mathcal{X})$ if and only if there exists a statistically dense subsequence $\{x_{n_{k}}\}_{k\in\mathbb{N}}$ of $\{x_{n}\}_{n\in\mathbb{N}}$ such that $\displaystyle{\lim_{k \rightarrow \infty}}x_{n_{k}} = x$.
\end{theorem} 

\begin{definition} \cite{Balcerzak}
Let $\mathcal{D}$ be a non-empty set and $(\mathcal{X},\rho)$ be a metric space and $f_{n} ~(n \in \mathbb{N}), ~f: \mathcal{D} \rightarrow (\mathcal{X},\rho)$ be functions. Then
\begin{itemize}
\item[$(i)$]  $\{f_{n}\}_{n\in\mathbb{N}}$ is said to be statistically pointwise convergent to the function $f$ on $\mathcal{D}$, if for each $x \in \mathcal{D}$ and for every $\epsilon > 0$ there exists $\mathcal{A} = \mathcal{A}(\epsilon,x) \subset \mathbb{N}$ such that $d(\mathcal{A}) = 0$ and $\rho(f_{n}(x),f(x)) < \epsilon$ for all $n \in \mathbb{N} \setminus \mathcal{A}$.
In this case, $\{f_{n}\}_{n\in\mathbb{N}}$ is said to be statistically convergent to $f$ and is denoted by $f_{n} \stackrel{st}{\longrightarrow} f$ on $\mathcal{D}$.

\item[$(ii)$] $\{f_{n}\}_{n\in\mathbb{N}}$ is said to be statistically uniformly convergent to the function $f$ on $\mathcal{D}$, if for each $\epsilon > 0$, there exists $\mathcal{A} = \mathcal{A}(\epsilon) \subset \mathbb{N}$ such that $d(\mathcal{A}) = 0$ and for all $x \in \mathcal{D}, ~\rho(f_{n}(x),f(x)) < \epsilon$ for all $n \in \mathbb{N} \setminus \mathcal{A}$.
In this case, we write $f_{n} \stackrel{st}{\rightrightarrows} f$ on $\mathcal{D}$.

\item[$(iii)$] $\{f_{n}\}_{n\in\mathbb{N}}$ is said to be equi-statistically convergent to $f$ if for each $\epsilon > 0$, the sequence of functions $\{\mathcal{F}_{j,\epsilon}\}_{j\in\mathbb{N}}$ is uniformly convergent to the zero function on $\mathcal{D}$, where for each $j\in \mathbb{N}, ~\mathcal{F}_{j,\epsilon}(x) = d_{j}(\{n \in \mathbb{N}: \rho(f_{n}(x),f(x)) \geq \epsilon\}), ~x \in \mathcal{D}$.
In this case we write, $f_{n} \stackrel{eq-st}{\longrightarrow} f$ on $\mathcal{D}$.
\end{itemize}
\end{definition}

Throughout the paper $(\mathcal{D},\mathfrak{M})$ denotes a measurable space and $(\mathcal{D},\mathfrak{M},\mu)$ denotes a measure space, where $\mathcal{D}$ is a non-empty set, $\mathfrak{M}$ is a $\sigma-algebra$ of subsets of $\mathcal{D}$ and $\mu$ is a measure on $\mathfrak{M}$. Let $(\mathcal{X},\rho)$ be a metric space and $\mathscr{B}(\mathcal{X})$ be the family of all Borel sets of $\mathcal{X}$ i.e. the $\sigma$-algebra generated by all open sets of $(\mathcal{X},\rho)$. We consider the measurable space $(\mathcal{X},\mathscr{B}(\mathcal{X}))$.

A function $f:(\mathcal{D},\mathfrak{M}) \rightarrow (\mathcal{X},\mathscr{B}(\mathcal{X}))$ is said to be measurable if 
\begin{align*}
f^{-1}(B) \in \mathfrak{M} ~\forall~ B \in \mathscr{B}(\mathcal{X}).
\end{align*} 
If $f: (\mathcal{D},\mathfrak{M}) \rightarrow (\mathcal{X},\mathscr{B}(\mathcal{X}))$ is a function such that $f^{-1}(U) \in \mathfrak{M}$ for all open set $U$ in $(\mathcal{X},\rho)$, then the $\sigma- algebra ~\{B \subset \mathcal{X}: f^{-1}(B) \in \mathfrak{M}\}$ contains all open sets in $(\mathcal{X},\rho)$ and so it contains $\mathscr{B}(\mathcal{X})$ and then $f$ becomes measurable. So we can say that a function $f: (\mathcal{D},\mathfrak{M}) \rightarrow (\mathcal{X},\mathscr{B}(\mathcal{X}))$ is measurable if
\begin{align*}
f^{-1}(U) \in \mathfrak{M} ~\mbox{for all open sets}~ U \in \mathscr{B}(\mathcal{X}).
\end{align*}

Now, if $f:(\mathcal{D},\mathfrak{M}) \rightarrow (\mathcal{X},\mathscr{B}(\mathcal{X}))$ is a measurable function, then for $p \in \mathcal{X}$, the function  $\phi_{p}:(\mathcal{D},\mathfrak{M}) \rightarrow \mathbb{R}$ defined as: $\phi_{p}(x) = \rho(f(x),p)$, for all $x \in \mathcal{D}$, is measurable since for every $c > 0$,
$\phi_{p}^{-1}(- \infty, c) = \{x \in \mathcal{D}: \rho(f(x),p) < c\} = f^{-1}(B_{\rho}(p;c)) \in \mathfrak{M}$ and for $c \leq 0, ~\phi_{p}^{-1}(- \infty, c) = \emptyset$.

Again if $(\mathcal{X},\rho)$ is a separable metric space and $A$ is a countable dense subset of $\mathcal{X}$, then the collection of all open balls $\mathcal{B} = \{B_{\rho}(a;r): a \in A ~\mbox{and}~ r \in \mathbb{Q}^{+}\}$ forms a countable base for the metric topology $\tau(\rho)$ of $\mathcal{X}$, and for each $a \in A$, the function $\phi_{a}:(\mathcal{D},\mathfrak{M}) \rightarrow \mathbb{R}$ defined by: $\phi_{a}(x) = \rho(f(x),a)$ is measurable, and so $f$ is measurable, since
for any open subset $U$ of $(\mathcal{X},\rho)$,
\begin{align*}
f^{-1}(U) &= f^{-1}\left(\bigcup_{a \in A'} \bigcup_{r \in \mathbb{Q}^{+}} B_{\rho}(a,r)\right), ~\mbox{for some}~ A' \subset A \\
&= \bigcup_{a \in A'} \bigcup_{r \in \mathbb{Q}^{+}} f^{-1}\left(B_{\rho}(a,r)\right) 
= \bigcup_{a \in A'} \bigcup_{r \in \mathbb{Q}^{+}} \left\{x \in \mathcal{D}: \rho(f(x),a) < r\right\} = \bigcup_{a \in A'} \bigcup_{r \in \mathbb{Q}^{+}} \phi_{a}^{-1}(-\infty,r).
\end{align*}

Thus, \textit{if $(\mathcal{X},\rho)$ is a separable metric space with a countable dense subset $A$, then a function $f:(\mathcal{D},\mathfrak{M}) \rightarrow (\mathcal{X},\mathscr{B}(\mathcal{X}))$ is measurable if and only if for each $a \in A$ the function $\phi_{a}:(\mathcal{D},\mathfrak{M}) \rightarrow \mathbb{R}$ defined by $\phi_{a}(x) = \rho(f(x),a), ~x \in \mathcal{D}$ is measurable.}


\section{\textbf{Statistical convergence almost everywhere and statistical convergence in measure}}

Throughout the paper $(\mathcal{X},\rho)$ denotes a separable metric space, $\mathscr{B}(\mathcal{X})$ denotes the $\sigma-algebra$  of all Borel sets of $\mathcal{X}$, $(\mathcal{D},\mathfrak{M},\mu)$ is a measure space and $f, g, f_{n}, g_{n} ~(n \in \mathbb{N})$ are functions from $(\mathcal{D},\mathfrak{M},\mu)$ to $(\mathcal{X},\mathscr{B}(\mathcal{X}))$. 

\begin{definition}
A sequence $\{f_{n}\}_{n\in\mathbb{N}}$ is said to be statistically convergent to $f$ almost everywhere on $\mathcal{D}$, if there exists $E_{o} \in \mathfrak{M}$, such that $\mu(E_{o}) = 0$ and for all $x \in \mathcal{D} \setminus E_{o}, ~st-\displaystyle{\lim_{n\rightarrow \infty}} \rho(f_{n}(x),f(x)) = 0$ i.e. for every $x \in \mathcal{D} \setminus E_{o}$ and for every $\epsilon > 0$, there exists $\mathcal{A} = \mathcal{A}(\epsilon,x) \subset \mathbb{N}$ such that $d(\mathcal{A}) = 0$ and $\rho(f_{n}(x),f(x)) < \epsilon$ for all $n \in \mathbb{N} \setminus \mathcal{A}$.

In this case, we write $f_{n} \stackrel{st}{\longrightarrow} f ~a.e.$ on $\mathcal{D}$.
\end{definition}

\begin{theorem}
Let $f_{n} \stackrel{st}{\longrightarrow} f ~a.e.$ and $f_{n} \stackrel{st}{\longrightarrow} g ~a.e.$ on $\mathcal{D}$. Then $f = g ~a.e.$ on $\mathcal{D}$. 
\end{theorem}

\begin{proof}
Since $f_{n} \stackrel{st}{\longrightarrow} f ~a.e.$ and $f_{n} \stackrel{st}{\longrightarrow} g ~a.e.$ on $\mathcal{D}$, there exists $E \in \mathfrak{M}$ such that $\mu(E) = 0$ and $st-\displaystyle{\lim_{n\rightarrow \infty}} \rho(f_{n}(x),f(x)) = 0$ and $st-\displaystyle{\lim_{n\rightarrow \infty}} \rho(f_{n}(x),g(x)) = 0$ for all $x \in \mathcal{D} \setminus E$.

Let $x \in \mathcal{D} \setminus E$ and $\epsilon > 0$ be given. Then there exists $\mathcal{A} = \mathcal{A}(\epsilon,x) \subset \mathbb{N}$ such that $d(\mathcal{A}) = 0$ and 
\begin{align*}
&\rho(f_{n}(x),f(x)) < \frac{\epsilon}{2} ~\mbox{and}~ \rho(f_{n}(x),g(x)) < \frac{\epsilon}{2}, ~\mbox{for all}~ n \in \mathbb{N} \setminus \mathcal{A}.
\end{align*}
Choose $k \in \mathbb{N} \setminus \mathcal{A}$. Then we have
\begin{align*}
\rho(f(x),g(x)) \leq \rho(f(x),f_{k}(x)) + \rho(f_{k}(x),g(x)) 
< \frac{\epsilon}{2} + \frac{\epsilon}{2} = \epsilon.
\end{align*}
Since $\epsilon > 0$ is arbitrary, so $\rho(f(x),g(x)) = 0$ and hence $f(x) = g(x)$. Since $x \in \mathcal{D} \setminus E$ is arbitrary, so $f = g ~a.e.$ on $\mathcal{D}$.
\end{proof}

\begin{theorem}
Let $f_{n} \stackrel{st}{\longrightarrow} f ~a.e.$ on $\mathcal{D}$ and for each $n \in \mathbb{N}, ~f_{n} = g_{n} ~a.e.$ on $\mathcal{D}$. Then $g_{n} \stackrel{st}{\longrightarrow} f ~a.e.$ on $\mathcal{D}$.
\end{theorem}

\begin{proof}
Since $f_{n} \stackrel{st}{\longrightarrow} f ~a.e.$ on $\mathcal{D}$, there exists $E_{o} \in \mathfrak{M}$ such that $\mu(E_{o}) = 0$ and for all $x \in \mathcal{D} \setminus E_{o}$ we have
$st-\displaystyle{\lim_{n\rightarrow \infty}} \rho(f_{n}(x),f(x)) = 0$.

Again, since for each $n \in \mathbb{N}, ~f_{n} = g_{n} ~a.e.$ on $\mathcal{D}$, there exists $E_{n} \in \mathfrak{M}$ such that $\mu(E_{n}) = 0$ and $f_{n}(x) = g_{n}(x)$ for all $x \in \mathcal{D} \setminus E_{n}$. Let $E = \displaystyle{\bigcup^{\infty}_{n =0}} E_{n}$. Then $E \in \mathfrak{M}$ with $\mu(E) = 0$ and for all $x \in \mathcal{D} \setminus E$, we have
$st-\displaystyle{\lim_{n\rightarrow \infty}} \rho(g_{n}(x),f(x)) = st-\displaystyle{\lim_{n\rightarrow \infty}} \rho(f_{n}(x),f(x)) = 0$.
Therefore, $g_{n} \stackrel{st}{\longrightarrow} f ~a.e.$ on $\mathcal{D}$.
\end{proof}

\begin{theorem}
Let $(\mathcal{X},\rho)$ be a complete separable metric space and for each $n \in \mathbb{N}$, let $f_{n}: (\mathcal{D},\mathfrak{M},\mu) \rightarrow (\mathcal{X},\mathscr{B}(\mathcal{X}))$ be a measurable function. Then $\{x \in \mathcal{D}: \{f_{n}(x)\}_{n\in\mathbb{N}} ~\mbox{is statistically convergent}\}$ is measurable.
\end{theorem}

\begin{proof}
Let $\mathcal{A}$ be a countable dense subset of $(\mathcal{X},\rho)$. Then for $x \in \mathcal{D}$, we see that the sequence $\{f_{n}(x)\}_{n\in\mathbb{N}}$ is statistically convergent if and only if for every $k \in \mathbb{N}$, there exists $a_{k} \in \mathcal{A}$ such that $d(\{n \in \mathbb{N}: \rho(f_{n}(x),a_{k}) \geq \frac{1}{k}\}) = 0$. So we have,
\begin{align*}
\left\{x \in \mathcal{D}: \{f_{n}(x)\}_{n\in\mathbb{N}}~ \mbox{is statistically convergent}
\right\} \\ = \bigcap_{k \in \mathbb{N}} \bigcup_{a \in \mathcal{A}} \left\{x \in \mathcal{D}: d\left(\left\{n \in \mathbb{N}: \rho(f_{n}(x),a) \geq \frac{1}{k}\right\}\right) = 0\right\}.
\end{align*}
Now let $k \in \mathbb{N}$ and the corresponding $a_{k} \in \mathcal{A}$ be fixed. Then we have,
\begin{align*}
&d\left(\left\{n \in \mathbb{N}: \rho(f_{n}(x),a_{k}) \geq \frac{1}{k}\right\}\right) = 0 \\
\Leftrightarrow~ \forall~ p \in \mathbb{N}, ~\exists~ j(p) \in \mathbb{N} &~\mbox{such that}~ d_{j}\left(\left\{n \in \mathbb{N}: \rho(f_{n}(x),a_{k}) \geq \frac{1}{k}\right\}\right) < \frac{1}{p}, ~\forall~ j \geq j(p).
\end{align*}
So, we have
\begin{align*}
&\left\{x \in \mathcal{D}: d\left(\left\{n \in \mathbb{N}: \rho(f_{n}(x),a_{k}) \geq \frac{1}{k}\right\}\right) = 0\right\} \\ = &\bigcap_{p \in \mathbb{N}} \bigcup_{j(p) \in\mathbb{N}} \bigcap_{j \geq j(p)} \left\{x \in \mathcal{D}:d_{j}\left(\left\{n \in \mathbb{N}: \rho(f_{n}(x),a_{k}) \geq \frac{1}{k}\right\}\right) < \frac{1}{p}\right\}.
\end{align*}
Let $p \in \mathbb{N}$ be fixed and for each $n \in \mathbb{N}$, let $\mathcal{A}^{p}_{n} = \{x \in \mathcal{D}: \rho(f_{n}(x),a_{k}) \geq \frac{1}{k}\}$. Since for each $n \in \mathbb{N}, ~f_{n}$ is a measurable function and $(\mathcal{X},\rho)$ is separable, so the set $\mathcal{A}^{p}_{n}$ is measurable. Then, for each $n \in \mathbb{N}$, the characteristic function $\chi_{A^{p}_{n}}: (\mathcal{D},\mathfrak{M},\mu) \rightarrow \mathbb{R}$ is measurable. Now,
\begin{align*}
&x \in \left\{x \in \mathcal{D}:d_{j}\left(\left\{n \in \mathbb{N}: \rho(f_{n}(x),a_{k}) \geq \frac{1}{k}\right\}\right) < \frac{1}{p}\right\} \\ 
\Leftrightarrow~ &\frac{1}{j}\left|\left\{n \leq j: \rho(f_{n}(x),a_{k}) \geq \frac{1}{k}\right\}\right| < \frac{1}{p} 
\Leftrightarrow~  \frac{1}{j} \sum_{n = 1}^{j} \chi_{A^{p}_{n}}(x) < \frac{1}{p} \Leftrightarrow~ x \in \left(\frac{1}{j} \sum_{n = 1}^{j} \chi_{A^{p}_{n}}\right)^{-1} \left(-\infty, \frac{1}{p}\right).
\end{align*}
So, we have
\begin{align*}
&\left\{x \in \mathcal{D}:d_{j}\left(\left\{n \in \mathbb{N}: \rho(f_{n}(x),a_{k}) \geq \frac{1}{k}\right\}\right) < \frac{1}{p}\right\} = \left(\frac{1}{j} \sum_{n = 1}^{j} \chi_{A^{p}_{n}}\right)^{-1} \left(-\infty, \frac{1}{p}\right) \in \mathfrak{M} \\
\Rightarrow~ & \left\{x \in \mathcal{D}: d\left(\left\{n \in \mathbb{N}: \rho(f_{n}(x),a_{k}) \geq \frac{1}{k}\right\}\right) = 0\right\} \in \mathfrak{M} \\
\Rightarrow~ & \left\{x \in \mathcal{D}: \{f_{n}(x)\}_{n\in\mathbb{N}}~ \mbox{is statistically convergent}\right\} ~\mbox{is measurable}.
\end{align*}
\end{proof}

\begin{theorem}
If $f_{n} \stackrel{st}{\longrightarrow} f$ and $f_{n}$ is measurable for all $n \in \mathbb{N}$, then $f$ is measurable. 
\end{theorem}

\begin{proof}
It is sufficient to show that $f^{-1}(U) \in \mathfrak{M}$ for every open subset $U$ of $(\mathcal{X},\rho)$. Since $(\mathcal{X},\rho)$ is separable, there exists a countable dense subset $A$ of $(\mathcal{X},\rho)$ such that 
\begin{align*}
f^{-1}\left(U\right) = \bigcup_{a \in A} \bigcup_{r \in \mathbb{Q}^{+}} \left\{x \in \mathcal{D}: \rho(f(x),a) < r\right\}.
\end{align*} 
Let $x_{o} \in \left\{x \in \mathcal{D}: \rho(f(x),a) < r\right\}$ be fixed. Then we have, $st-\displaystyle{\lim_{n \rightarrow \infty}} \rho(f_{n}(x_{o}),f(x_{o})) = 0$ and so,  $st-\displaystyle{\lim_{n \rightarrow \infty}} \rho(f_{n}(x_{o}),a) = \rho(f(x_{o}),a)$. Then, by Theorem \ref{Theorem2.1}, there exists $\{n_{1} < n_{2} < \ldots\} \subset \mathbb{N}$ such that $d(\{n_{1} < n_{2} < \ldots\})= 1$ and $\displaystyle{\lim_{k \rightarrow \infty}} \rho(f_{n_{k}}(x_{o}),a) = \rho(f(x_{o}),a)$. This implies $\displaystyle{\limsup_{k \rightarrow \infty}} ~\rho(f_{n_{k}}(x_{o}),a) = \rho(f(x_{o}),a)$. Now
\begin{align*}
\inf_{k \geq 1} \sup_{j \geq k} ~\rho(f_{n_{j}}(x_{o}),a) = \rho(f(x_{o}),a) < r &\Leftrightarrow~ \exists~ k_{o} \in \mathbb{N} ~\mbox{such that}~ \sup_{j \geq k_{o}} ~\rho(f_{n_{j}}(x_{o}),a) < r \\
&\Leftrightarrow~ \exists~ p_{o} \in \mathbb{N}~ \mbox{such that}~ \rho(f_{n_{j}}(x_{o}),a) \leq r - \frac{1}{p_{o}}, ~\forall~ j \geq k_{o} \\
&\Leftrightarrow~ x_{o} \in \bigcup_{p \geq 1} \bigcup_{k \geq 1} \bigcap_{j \geq k} \left\{x \in \mathcal{D}: \rho(f_{n_{j}}(x),a) \leq r - \frac{1}{p}\right\}.
\end{align*}
Therefore, $\left\{x \in \mathcal{D}: \rho(f(x),a) < r\right\} = \bigcup_{p \geq 1} \bigcup_{k \geq 1} \bigcap_{j \geq k} \left\{x \in \mathcal{D}: \rho(f_{n_{j}}(x),a) \leq r - \frac{1}{p}\right\}$. Since each $f_{n}$ is measurable and $(\mathcal{X},\rho)$ is separable, so the set $\left\{x \in \mathcal{D}: \rho(f_{n_{j}}(x),a) \leq r - \frac{1}{p}\right\}$ is measurable and so, $\left\{x \in \mathcal{D}: \rho(f(x),a) < r\right\} \in \mathfrak{M}$. This gives $f^{-1}(U) \in \mathfrak{M}$. Consequently, $f$ is measurable. 
\end{proof}

We now introduce the notion of statistical convergence in measure for a sequence of separable metric space valued measurable functions, which naturally extends the classical notion of convergence in measure of a sequence of real valued measurable functions. Note that, if $f, g:(\mathcal{D},\mathfrak{M}) \rightarrow (\mathcal{X},\mathscr{B}(\mathcal{X}))$ are two measurable functions, where $(\mathcal{X},\rho)$ is a separable metric space with a countable dense subset $A$, then for any $\epsilon > 0$ we have,
\begin{align*}
\{x \in \mathcal{D}: \rho(f(x),g(x)) < \epsilon\} = \bigcup_{a \in A'} \bigcup_{r \in \mathbb{Q}^{+} \atop 2r<\epsilon} \left(\left\{x \in \mathcal{D}: \rho(f(x),a) < r\right\} \cap \left\{x \in \mathcal{D}: \rho(g(x),a) < r\right\}\right), 
\end{align*}
for some $A^{'} \subset A$, and so the set $\{x \in \mathcal{D}: \rho(f(x),g(x)) < \epsilon\}$ is a measurable subset of $\mathcal{D}$ and then $\{x \in \mathcal{D}: \rho(f(x),g(x)) \geq \epsilon\}$ is a measurable subset of $\mathcal{D}$. From here onward $f, f_{n} ~(n \in \mathbb{N}): (\mathcal{D},\mathfrak{M},\mu) \rightarrow (\mathcal{X},\mathscr{B}(\mathcal{X}))$ are considered as measurable functions.

\begin{definition}
A sequence $\{f_{n}\}_{n\in \mathbb{N}}$ is said to be convergent in measure to a function $f$ on $\mathcal{D}$, if for every $\epsilon > 0$,
\begin{align*}
\mu(\{x \in \mathcal{D}: \rho(f_{n}(x),f(x))\geq \epsilon\}) \longrightarrow 0 ~\mbox{as}~ n \rightarrow \infty,
\end{align*}
i.e. if for every $\epsilon > 0$ and for each $\eta > 0$, there exists $n_{o} \in \mathbb{N}$, such that
\begin{align*}
\mu(\{x \in \mathcal{D}: \rho(f_{n}(x),f(x))\geq \epsilon\}) < \eta, ~\mbox{for all}~ n \geq n_{o}.
\end{align*}
	
In this case, we write $f_{n} \stackrel{\mu}{\longrightarrow} f$ on $\mathcal{D}$.
\end{definition}

\begin{definition}
A sequence $\{f_{n}\}_{n\in \mathbb{N}}$ is said to be statistically convergent in measure to a function $f$ on $\mathcal{D}$, if for every $\epsilon > 0$,
\begin{align*}
\mu(\{x \in \mathcal{D}: \rho(f_{n}(x),f(x))\geq \epsilon\}) \stackrel{st}{\longrightarrow} 0 ~\mbox{as}~ n \rightarrow \infty,
\end{align*}
i.e. if for every $\epsilon > 0$ and for each $\eta > 0$,
\begin{align*}
d(\{n \leq j: \mu(\{x \in \mathcal{D}: \rho(f_{n}(x),f(x))\geq \epsilon\}) \geq \eta\}) = 0.
\end{align*}

In this case, we write $f_{n} \stackrel{st-\mu}{\longrightarrow} f$ on $\mathcal{D}$.
\end{definition}

In the following example, we show that a sequence of functions which is statistical convergence in measure need not be convergent in measure.

\begin{example} \label{Examp3.1}
Let $\mathcal{X} = \textbf{C}[0,1]$, the metric space of all real valued continuous functions on $[0,1]$, equipped with the sup metric
\begin{align*}
\rho(f,g) = \sup_{0\leq t \leq 1} |f(t) - g(t)|, ~\mbox{for}~ f, g \in \mathcal{X}.
\end{align*}
Then $(\mathcal{X},\rho)$ is a separable metric space. We consider the measure space $(\mathcal{D},\mathfrak{M},\mu)$ where $\mathcal{D} = [0,1], ~\mathfrak{M} = \sigma-algebra$ of all Lebesgue measurable subsets of $[0,1]$ and $m$ is the Lebesgue measure on $\mathfrak{M}$. 

We write $\mathbb{N} = \cup^{\infty}_{k = 0}B_{k}$, where $B_{k} = \{2^{k} + j:0 \leq j < 2^{k}\}$ for $k \geq 0$. For each $n \in \mathbb{N}$, let $I_{n} = [\frac{j}{2^k},\frac{j+1}{2^k}]$ if $n \in B_{k} ~(k \geq 0)$.

Now for each $n \in B_{k}$, let $f_{n}: (\mathcal{D},\mathfrak{M},\mu)\rightarrow (\mathcal{X},\mathscr{B}(\mathcal{X}))$ be defined as follows:
\begin{align*}
&\mbox{if}~ n \in \mathcal{P},~ f_{n}(x)(t) = \begin{cases}
t^{\frac{1}{n}}, &\mbox{if}~ x \in I_{n} \\
1, &\mbox{if}~ x \in \mathcal{D} \setminus I_{n},
\end{cases} \\
&\mbox{and if}~ n \in \mathbb{N}\setminus \mathcal{P},~ f_{n}(x)(t) = \begin{cases}
t, &\mbox{if}~ x \in I_{n} \\
0, &\mbox{if}~ x \in \mathcal{D} \setminus I_{n}, ~\forall~ t \in [0,1],
\end{cases}
\end{align*}
where $\mathcal{P}$ denotes the set of all perfect square natural numbers and $\mathscr{B}(\mathcal{X})$ is the class of all Borel sets $\mathcal{X}$, and $f: (\mathcal{D},\mathfrak{M},\mu)\rightarrow (\mathcal{X},\mathscr{B}(\mathcal{X}))$, be defined as follows: 
\begin{align*}
f(x)(t) = 0, ~\forall~ t \in [0,1], ~\mbox{for each}~ x \in \mathcal{D}.
\end{align*}
Then $f$ and each $f_{n} ~(n \in \mathbb{N})$ are measurable. Now for $n \in B_{k}$,
\begin{align*}
&\mbox{if}~ n \in \mathcal{P}, ~\rho(f_{n}(x),f(x)) = 1, ~\mbox{for all}~ x \in \mathcal{D} \\
&\mbox{and, if}~ n \in \mathbb{N} \setminus \mathcal{P}, ~\rho(f_{n}(x),f(x)) = \begin{cases}
1, &\mbox{if}~ x \in I_{n} \\
0, &\mbox{otherwise}.
\end{cases}
\end{align*}
So, for any $0 < \epsilon \leq 1$, we have
\begin{align*}
&\left\{x \in \mathcal{D}: \rho(f_{n}(x),f(x)) \geq \epsilon\right\} = \begin{cases}
\mathcal{D}, &\mbox{if}~ n \in \mathcal{P} \\
I_{n}, &\mbox{if}~ n \in \mathbb{N} \setminus \mathcal{P}
\end{cases} \\
\mbox{and so}~&m\left(\left\{x \in \mathcal{D}: \rho(f_{n}(x),f(x)) \geq \epsilon\right\}\right) = \begin{cases}
1, &\mbox{if}~ n \in \mathcal{P} \\
\frac{1}{2^k}, &\mbox{if}~ n \in \mathbb{N} \setminus \mathcal{P}.
\end{cases}
\end{align*}
Let $\sigma > 0$ be given. Then we have
\begin{align*}
&d\left(\left\{n \in \mathbb{N}: m\left(\left\{x \in \mathcal{D}: \rho(f_{n}(x),f(x)) \geq \epsilon\right\}\right) \geq \sigma\right\}\right) = 0 \\
\Rightarrow~ &st-\displaystyle{\lim_{n \rightarrow \infty}} m \left(\left\{x \in \mathcal{D}: \rho(f_{n}(x),f(x)) \geq \epsilon\right\}\right) = 0 \\
\Rightarrow~ & f_{n} \stackrel{st-m}{\longrightarrow} f ~\mbox{on}~ \mathcal{D}.
\end{align*}
But $f_{n} \stackrel{\textbf{m}}{\nrightarrow} f$ on $\mathcal{D}$.
\end{example}

\begin{theorem}
If $f_{n} \stackrel{st}{\rightrightarrows} f$, then $f_{n} \stackrel{st-\mu}{\longrightarrow} f$.
\end{theorem}

\begin{proof}
Let $\epsilon > 0$ be given. Since $\{f_{n}\} \stackrel{st}{\rightrightarrows} f$ on $\mathcal{D}$, so there exists $\mathcal{A} = \mathcal{A}(\epsilon) \subset \mathbb{N}$ such that $d(\mathcal{A}) = 0$ and for all $x \in \mathcal{D}$ we have $\rho(f_{n}(x),f(x)) < \epsilon$, for all $n \in \mathbb{N} \setminus \mathcal{A}$.
So, we have
\begin{align*}
\{x \in \mathcal{D}: \rho(f_{n}(x),f(x)) \geq \epsilon\} = \emptyset, ~\forall~ n \in \mathbb{N} \setminus \mathcal{A} 
\Rightarrow~ \{n \in \mathbb{N}: \{x \in \mathcal{D}: \rho(f_{n}(x),f(x)) \geq \epsilon\} \neq \emptyset\} \subset \mathcal{A}.
\end{align*}
Let $\eta > 0$ be given. Then,
\begin{align*}
&\{n \in \mathbb{N}: \mu(\{x \in \mathcal{D}: \rho(f_{n}(x),f(x))\geq \epsilon\}) \geq \eta\}  \subset \{n \in \mathbb{N}: \{x \in \mathcal{D}: \rho(f_{n}(x),f(x))\geq \epsilon\} \neq \emptyset\} \\
\Rightarrow~ &\{n \in \mathbb{N}: \mu(\{x \in \mathcal{D}: \rho(f_{n}(x),f(x)) \geq \epsilon\}) \geq \eta\} \subset \mathcal{A} \\
\Rightarrow~ & d(\{n \in \mathbb{N}: \mu(\{x \in \mathcal{D}: \rho(f_{n}(x),f(x)) \geq \epsilon\}) \geq \eta\}) = 0 \\
\Rightarrow~ &f_{n} \stackrel{st-\mu}{\longrightarrow} f ~\mbox{on}~ \mathcal{D}.
\end{align*}
\end{proof}

Fast \cite{Fa} and Steinhaus \cite{Sten} independently proved that, if a sequence $\{f_{n}\}_{n\in\mathbb{N}}$ of real valued measurable functions is statistically pointwise convergent to $f$, then it is statistically convergent in measure to $f$. Here we present the statistical version of the result for a sequence of metric space valued measurable functions.

\begin{theorem}
Let $(\mathcal{D},\mathfrak{M},\mu)$ be a finite measure space. If $\{f_{n}\}_{n\in \mathbb{N}}$ is statistically convergent to $f$ almost everywhere on $\mathcal{D}$, then it is statistically convergent in measure to $f$ on $\mathcal{D}$.
\end{theorem}

\begin{proof}
Since $f_{n} \stackrel{st}{\longrightarrow} f ~a.e.$ on $\mathcal{D}$, there exists $E_{o} \in \mathfrak{M}$ such that $\mu(E_{o}) = 0$ and 
\begin{align*}
st-\displaystyle{\lim_{k \rightarrow \infty}} \rho(f_{k}(x),f(x)) = 0 ~\mbox{for all}~ x \in \mathcal{D} \setminus E_{o}.
\end{align*}
Let $\epsilon > 0$ be given. For each $k \in \mathbb{N}$, let
$E^{\epsilon}_{k} = \{x \in \mathcal{D}: \rho(f_{k}(x),f(x)) \geq \epsilon\}$. Then for each $k \in \mathbb{N}, ~E^{\epsilon}_{k}$ is measurable and the characteristic function $\mathlarger{\chi}_{E^{\epsilon}_{k}} : (\mathcal{D},\mathfrak{M},\mu) \rightarrow (\mathbb{R},\mathcal{S},m)$, where $\mathcal{S}$ is the $\sigma-algebra$ of all Lebesgue measurable subsets of $\mathbb{R}$ and $m$ be the Lebesgue measure on $\mathcal{S}$, is integrable with respect to $\mu$ on $\mathcal{D}$. We will now show that $\mu(E^{\epsilon}_{k}) = \textstyle{\int_{\mathcal{D}} \chi_{E^{\epsilon}_{k}} \, d\mu} \stackrel{st}{\longrightarrow} 0$ as $k \rightarrow \infty$.

Now let $x \in \mathcal{D} \setminus E_{o}$ and $\delta > 0$. Then,
\begin{align*}
& d(\{k \in \mathbb{N}: \rho(f_{k}(x),f(x)) \geq \epsilon\}) = 0 ~\mbox{and so}\\
\Rightarrow~ & d\left(\left\{k \in \mathbb{N}: \chi_{E^{\epsilon}_{k}} (x) \geq \frac{\delta}{2}\right\}\right) \leq d(\{k \in \mathbb{N}: x \in E^{\epsilon}_{k}\}) = 0, \\
\Rightarrow~ & \displaystyle{\lim_{n \rightarrow \infty}} ~\frac{1}{n} \left|\left\{k \leq n: \chi_{E^{\epsilon}_{k}} (x) \geq \frac{\delta}{2}\right\}\right| = 0.
\end{align*}
Then for each $n \in \mathbb{N}$, 
\begin{align} \label{eq1}
\frac{1}{n} ~\displaystyle{\sum^{n}_{k=1}} \chi_{E^{\epsilon}_{k}}(x) &= \frac{1}{n} \displaystyle{\sum^{n}_{k=1 \atop \chi_{E^{\epsilon}_{k}} (x) \geq \frac{\delta}{2}}} \chi_{E^{\epsilon}_{k}}(x) + \frac{1}{n} \displaystyle{\sum^{n}_{k=1 \atop \chi_{E^{\epsilon}_{k}} (x) < \frac{\delta}{2}}} \chi_{E^{\epsilon}_{k}}(x) \nonumber\\
& \leq \frac{1}{n} \left|\left\{k \leq n: \chi_{E^{\epsilon}_{k}} (x) \geq \frac{\delta}{2}\right\}\right| + \frac{1}{n}. n. \frac{\delta}{2} 
\end{align}
Since $\displaystyle{\lim_{n \rightarrow \infty}} \frac{1}{n} |\{k \leq n: \chi_{E^{\epsilon}_{k}}(x) \geq \frac{\delta}{2}\}| = 0$, there exists $n_{o} \in \mathbb{N}$ such that $\frac{1}{n} |\{k \leq n: \chi_{E^{\epsilon}_{k}}(x) \geq \frac{\delta}{2}\}| < \frac{\delta}{2}$ for all $n \geq n_{o}$. So from \eqref{eq1}, we have
\begin{align*}
\frac{1}{n} ~\displaystyle{\sum^{n}_{k=1}} \chi_{E^{\epsilon}_{k}}(x) < \delta, ~\mbox{for all}~ n \geq n_{o} 
~\Rightarrow~  \displaystyle{\lim_{n \rightarrow \infty}} ~\frac{1}{n} ~\displaystyle{\sum^{n}_{k=1}} \chi_{E^{\epsilon}_{k}}(x) = 0.
\end{align*}
Since $x \in \mathcal{D} \setminus E_{o}$ is arbitrary, the sequence $g_{n} = \frac{1}{n} ~\displaystyle{\sum^{n}_{k=1}} \chi_{E^{\epsilon}_{k}} \longrightarrow 0 ~a.e.$ on $\mathcal{D}$. Then $\{g_{n}\}_{n\in\mathbb{N}}$ is a bounded sequence of real valued measurable functions on $\mathcal{D}$, which is convergent almost everywhere to the zero function on $\mathcal{D}$ and $\mu(\mathcal{D}) < \infty$, so by Bounded convergence Theorem, we have
\begin{align} \label{eq2}
 \displaystyle{\lim_{n \rightarrow \infty} \int_{\mathcal{D}} g_{n} \, d\mu} = 0  
~\Rightarrow~ \displaystyle{\lim_{n \rightarrow \infty}}~ \frac{1}{n} ~\displaystyle{\sum^{n}_{k=1} \int_{\mathcal{D}} \chi_{E^{\epsilon}_{k}} \, d\mu} = 0.
\end{align} 
Now, let $\sigma > 0$ be given. Then
\begin{align*}
\displaystyle{\sum_{k =1}^{n} \int_{\mathcal{D}} \chi_{E^{\epsilon}_{k}} \, d\mu} &= \displaystyle{\sum_{k =1 \atop \mu(E^{\epsilon}_{k}) \geq \sigma}^{n} \int_{\mathcal{D}} \chi_{E^{\epsilon}_{k}} \, d\mu} + \displaystyle{\sum_{k =1 \atop \mu(E^{\epsilon}_{k}) < \sigma}^{n} \int_{\mathcal{D}} \chi_{E^{\epsilon}_{k}} \, d\mu} \\
& \geq \sigma . ~Card(\{k \leq n: \mu(E^{\epsilon}_{k}) \geq \sigma\})
\end{align*}
\begin{align*}
\Rightarrow~  \frac{1}{n} ~Card(\{k \leq n: \mu(E^{\epsilon}_{k}) \geq \sigma\}) \leq \frac{1}{n\sigma} ~\displaystyle{\sum_{k =1}^{n} \int_{\mathcal{D}} \chi_{E^{\epsilon}_{k}} \, d\mu}. ~\mbox{Then by}~ \eqref{eq2}
\end{align*}
\begin{align*}
&\displaystyle{\lim_{n \rightarrow \infty}} ~\frac{1}{n} Card(\left\{k \leq n: \mu(\{x \in \mathcal{D}: \rho(f_{k}(x),f(x)) \geq \epsilon\}) \geq \sigma\right\}) = 0 \\
\Rightarrow~ & st-\displaystyle{\lim_{k \rightarrow \infty}} \mu(\{x \in \mathcal{D}: \rho(f_{k}(x),f(x)) \geq \epsilon\}) = 0.
\end{align*}
Therefore, $f_{n} \stackrel{st-\mu}{\longrightarrow} f ~\mbox{on}~ \mathcal{D}.$
\end{proof}

\begin{remark}
The above result does not hold if $\mu$ is not a finite measure. To show this, we consider the following example.
\end{remark}

\begin{example}
We consider the measure space $(\mathcal{D},\mathfrak{M},m)$ and the metric space $(\mathcal{X},\rho)$ where $\mathcal{D} = \mathbb{R}, ~\mathfrak{M} =$ the class of all Lebesgue measurable subsets of $\mathbb{R}, ~m$ be the Lebesgue measure on $\mathfrak{M}, ~\mathcal{X} = \textbf{C}[1,2]$ the set of all real valued continuous functions on $[1,2]$ and $\rho$ be the $sup$ metric on $\mathcal{X}$.

For each $n \in \mathbb{N}$, let $f_{n}: (\mathcal{D},\mathfrak{M},m) \rightarrow (\mathcal{X},\mathscr{B}(\mathcal{X}))$ be defined as follows:
\begin{align*}
&f_{n}(x)(t) = \chi_{[n,n+1)}(x). ~t, ~\forall~ t \in [1,2], ~\forall~ x \in \mathcal{D}, ~\mbox{if}~ n \in \mathbb{N}\setminus \mathcal{P}\\
\mbox{and}~ &f_{n}(x)(t) = nt^2, ~\forall~ t \in [1,2], ~\mbox{and}~ x \in \mathcal{D}, ~\mbox{if}~ n \in \mathcal{P},
\end{align*} 
where $\mathscr{B}(\mathcal{X})$ is the class of all Borel subsets of $\mathcal{X}$. Then for each $n \in \mathbb{N}, ~f_{n}$ is measurable. Let $f:(\mathcal{D},\mathfrak{M},m) \rightarrow (\mathcal{X},\mathscr{B}(\mathcal{X}))$ be defined by
\begin{align*}
f(x)(t) = 0 ~\mbox{for each}~ x \in \mathcal{D} ~\mbox{and}~ \forall~ t \in [1,2].
\end{align*}
Then $f$ is also measurable and $f_{n} \stackrel{st}{\longrightarrow} f$ on $\mathcal{D}$. But we see that for $\epsilon = 1$,
\begin{align*}
& \left\{x \in \mathcal{D}: \rho(f_{n}(x),f(x)) \geq \epsilon\right\} = [n, n+1), ~\mbox{for all}~ n \in \mathbb{N} \setminus \mathcal{P} \\
\Rightarrow~ & m\left(\left\{x \in \mathcal{D}: \rho(f_{n}(x),f(x)) \geq \epsilon\right\}\right) = 1, ~\mbox{for all}~ n \in \mathbb{N} \setminus \mathcal{P} \\
\Rightarrow~ & \mathbb{N} \setminus \mathcal{P} \subset \left\{n \in \mathbb{N}: m\left(\left\{x \in \mathcal{D}: \rho(f_{n}(x),f(x)) \geq \epsilon\right\}\right) \geq 1\right\} \\
\Rightarrow~ & d\left(\left\{n \in \mathbb{N}: m\left(\left\{x \in \mathcal{D}: \rho(f_{n}(x),f(x)) \geq \epsilon\right\}\right) \geq 1\right\}\right) = 1.
\end{align*}
So, $f_{n} \stackrel{st-m}{\nrightarrow} f$ on $(\mathcal{D},\mathfrak{M},m)$.
\end{example}

\begin{theorem}
Let $(\mathcal{D},\mathfrak{M},\mu)$ be a finite measure space and let $f_{n} \stackrel{st-\mu}{\longrightarrow} f$ on $\mathcal{D}$. If there exists a sequence $\{\epsilon_{j}\}_{j\in\mathbb{N}}$ of positive real numbers such that $\epsilon_{j} \rightarrow 0$ as $j \rightarrow \infty$ and for each $j \in \mathbb{N}, ~d(\{k \in \mathbb{N}: \rho(f_{k}(x),f(x)) \geq \epsilon_{j}\})$ exists $a.e.$ on $\mathcal{D}$, then $f_{n} \stackrel{st}{\longrightarrow} f ~a.e.$ on $\mathcal{D}$.
\end{theorem}

\begin{proof}
Since $f_{n} \stackrel{st-\mu}{\longrightarrow} f$ on $\mathcal{D}$, so for each $j \in \mathbb{N}$, we have
\begin{align*}
st-\displaystyle{\lim_{k \rightarrow \infty}} \mu(\{x \in \mathcal{D}: \rho(f_{k}(x),f(x)) \geq \epsilon_{j}\}) = 0.
\end{align*}
Now let $E^{\epsilon_{j}}_{k} = \{x \in \mathcal{D}: \rho(f_{k}(x),f(x)) \geq \epsilon_{j}\}$, for $k, j \in \mathbb{N}$. Then for each fixed $j \in \mathbb{N}, ~\{E^{\epsilon_{j}}_{k}\}_{k\in\mathbb{N}}$ is a sequence of measurable subsets of $\mathcal{D}$, such that
\begin{align*}
&st-\displaystyle{\lim_{k \rightarrow \infty}} \mu(E^{\epsilon_{j}}_{k}) = 0 \\
\Rightarrow~ & st-\displaystyle{\lim_{k \rightarrow \infty} ~\int_{\mathcal{D}} \chi_{E^{\epsilon_{j}}_{k}} \, d\mu} = 0 \\
\Rightarrow~ & \displaystyle{\lim_{n \rightarrow \infty}} ~\frac{1}{n} ~\displaystyle{\sum_{k=1}^{n} \int_{\mathcal{D}} \chi_{E^{\epsilon_{j}}_{k}} \, d\mu} = 0 \\
\Rightarrow~ &\displaystyle{\liminf_{n \rightarrow \infty} \int_{\mathcal{D}}} \left(\frac{1}{n}~ \sum_{k=1}^{n} \chi_{E^{\epsilon_{j}}_{k}}\right) \, d\mu = 0.
\end{align*}
So, for each fixed $j \in \mathbb{N}, ~\left\{\frac{1}{n}~ \sum_{k=1}^{n} \chi_{E^{\epsilon_{j}}_{k}}\right\}_{n\in\mathbb{N}}$ is a sequence of non-negative real valued integrable functions over $\mathcal{D}$ such that $\displaystyle{\liminf_{n \rightarrow \infty} \int_{\mathcal{D}}} \left(\frac{1}{n}~ \sum_{k=1}^{n} \chi_{E^{\epsilon_{j}}_{k}}\right) \, d\mu < \infty$. Then, by using Fatou's Lemma, we have
\begin{align*}
&\displaystyle{\int_{\mathcal{D}} \left(\liminf_{n \rightarrow \infty} ~\frac{1}{n}~ \sum_{k=1}^{n} \chi_{E^{\epsilon_{j}}_{k}}\right) \, d\mu} \leq \displaystyle{\liminf_{n \rightarrow \infty} \int_{\mathcal{D}}} \left(\frac{1}{n}~ \sum_{k=1}^{n} \chi_{E^{\epsilon_{j}}_{k}}\right) \, d\mu = 0 \\
\Rightarrow~ & \liminf_{n \rightarrow \infty} ~\frac{1}{n}~ \sum_{k=1}^{n} \chi_{E^{\epsilon_{j}}_{k}} = 0 ~a.e. ~\mbox{on}~ \mathcal{D}.
\end{align*}
So, there exists a sequence $\{E_{j}\}_{j\in\mathbb{N}}$ of measurable subsets of $\mathcal{D}$ such that for each $j \in \mathbb{N}, ~\mu(E_{j}) = 0$ and
\begin{align*}
\liminf_{n \rightarrow \infty} ~\frac{1}{n}~ \sum_{k=1}^{n} \chi_{E^{\epsilon_{j}}_{k}}(x) = 0, ~\mbox{for all}~ x \in \mathcal{D} \setminus E_{j}.
\end{align*}
Let $E = \displaystyle{\cup^{\infty}_{j = 1}} E_{j}$. Then $\mu(E) = 0$ and for all $x \in \mathcal{D} \setminus E$
\begin{align} \label{eq3}
\liminf_{n \rightarrow \infty} ~\frac{1}{n}~ \sum_{k=1}^{n} \chi_{E^{\epsilon_{j}}_{k}}(x) = 0, ~\forall~ j \in \mathbb{N}.
\end{align}
Now by the hypothesis, for each $j \in \mathbb{N}, ~\exists~ F_{j} \in \mathfrak{M} ~\mbox{such that}~ \mu(F_{j}) = 0 ~\mbox{and}~ d(\{k \in \mathbb{N}: \rho(f_{k}(x),f(x)) \geq \epsilon_{j}\})$ exists, for all $x \in \mathcal{D} \setminus F_{j}$. Let $F = \left(\bigcup^{\infty}_{j = 1} F_{j}\right) \bigcup E$. Then $F \in \mathfrak{M}, ~\mu(F) = 0$ and so, for each $x \in \mathcal{D} \setminus F$ and for all $j \in \mathbb{N}$ we have
\begin{align*}
&d(\{k \in \mathbb{N}: \rho(f_{k}(x),f(x)) \geq \epsilon_{j}\}) ~\mbox{exists and so,}~ \displaystyle{\lim_{n \rightarrow \infty} \frac{1}{n} \sum_{k = 1}^{n}} \chi_{E^{\epsilon_{j}}_{k}} (x), ~\mbox{exists}. \\
&\mbox{This gives,}~ d(\{k \in \mathbb{N}: \rho(f_{k}(x),f(x)) \geq \epsilon_{j}\}) = 0 ~(\mbox{by}~ \eqref{eq3}) \\
\Rightarrow~ & st-\displaystyle{\lim_{k \rightarrow \infty}} \rho(f_{k}(x),f(x)) = 0.
\end{align*}
Since $x \in \mathcal{D} \setminus F$ is arbitrary, so $f_{n} \stackrel{st}{\longrightarrow} f ~a.e.$ on $\mathcal{D}$.
\end{proof}

\begin{theorem}
A sequence $\{f_{n}\}_{n\in\mathbb{N}}$ is statistically convergent in measure to $f$ if and only if there exists a statistically dense subsequence of $\{f_{n}\}_{n\in \mathbb{N}}$ which is convergent in measure to $f$. 
\end{theorem}

\begin{proof}
Let $f_{n} \stackrel{st-\mu}{\longrightarrow} f$ on $\mathcal{D}$. Then for each $p \in \mathbb{N}$, we have
\begin{align*}
st-\displaystyle{\lim_{n \rightarrow \infty}} \mu(\{x \in \mathcal{D}: \rho(f_{n}(x),f(x)) \geq \frac{1}{p}\}) = 0.
\end{align*}
Then by Theorem \ref{Theorem2.1}, there exists a strictly increasing sequence $\{n^{p}_{1}, n^{p}_{2}, n^{p}_{3}, \ldots\}$ of natural numbers such that $d(\{n^{p}_{1}, n^{p}_{2}, n^{p}_{3}, \ldots\})= 1$ and
\begin{align} \label{eq4}
\displaystyle{\lim_{k \rightarrow \infty}} \mu(\{x \in \mathcal{D}: \rho(f_{n^{p}_{k}}(x),f(x)) \geq \frac{1}{p}\}) = 0.
\end{align}
For each $p \in \mathbb{N}$, let $A_{p} = \mathbb{N} \setminus \{n^{p}_{k}: k \in \mathbb{N}\}$. Then $\{A_{p}\}_{p\in\mathbb{N}}$ is a sequence of subsets of natural numbers such that $d(A_{p})= 0$ for each $p \in \mathbb{N}$. For each $p \in \mathbb{N}$, we define $B_{p} = \displaystyle{\bigcup^{p}_{i=1}} A_{p}$. Then $B_{1} \subset B_{2} \subset B_{3} \subset \ldots$ and for each $p \in \mathbb{N}, ~d(B_{p}) = 0$. Then there exists a strictly increasing sequence $\{n_{p}\}_{p\in\mathbb{N}}$ of natural numbers such that 
\begin{align*}
\frac{1}{n} ~\left|B_{p} \cap \{1, 2, \ldots, n\}\right| < \frac{1}{2^p}, ~\mbox{for all}~ n \geq n_{p}.
\end{align*}
Let
\begin{align*}
\mathcal{A} = \bigcup^{\infty}_{p=1} \left(B_{p} \cap [n_{p-1}, n_{p})\right), ~\mbox{where}~ n_{o} = 1.
\end{align*}
Then $d(\mathcal{A}) = 0$ and $|A_{p} \setminus \mathcal{A}| < \infty$ for each $p \in \mathbb{N}$.
Then $d(\mathbb{N} \setminus \mathcal{A}) = 1$. We write $\mathbb{N} \setminus \mathcal{A}$ as $\{m_{1} < m_{2} < \ldots\}$. Then $\{f_{m_{k}}\}_{k\in\mathbb{N}}$ is a statistically dense subsequence of $\{f_{n}\}_{n\in\mathbb{N}}$. Let $\epsilon > 0$ be given. Then there exists $p_{o} \in \mathbb{N}$ such that $1/p_{o} < \epsilon$. Since $|A_{p_{o}} \setminus \mathcal{A}| < \infty$, so all but finitely many elements of $\{m_{1} < m_{2} < \ldots\}$, are in $\{n^{p_{o}}_{k}: k\in \mathbb{N}\}$. So, there exists $k_{o} \in \mathbb{N}$, such that
\begin{align*}
\mu(\{x \in \mathcal{D}: \rho(f_{m_{k}}(x),f(x)) \geq \epsilon\}) 
\leq \mu(\{x \in \mathcal{D}: \rho(f_{n^{p_{o}}_{k}}(x),f(x)) \geq \frac{1}{p_{o}}\}) < \epsilon, ~\forall~ k \geq k_{o} ~(\mbox{using}~ \eqref{eq4}).
\end{align*}
Therefore, $f_{m_{k}} \stackrel{\mu}{\longrightarrow} f$ on $\mathcal{D}$.

The converse holds trivially.
\end{proof}

\begin{theorem}
If $\{f_{n}\}_{n\in\mathbb{N}}$ is statistically convergent in measure to $f$ on $\mathcal{D}$, then there exists a subsequence of $\{f_{n}\}_{n\in\mathbb{N}}$, which is convergent to $f$ almost everywhere on $\mathcal{D}$. 
\end{theorem}

\begin{proof}
Let $f_{n} \stackrel{st-\mu}{\longrightarrow} f$ on $\mathcal{D}$. Then for each $m \in \mathbb{N}$, 
\begin{align*}
&d\left(\left\{k \in \mathbb{N}: \mu(\{x \in \mathcal{D}: \rho(f_{k}(x),f(x)) \geq \frac{1}{m}\}) \geq \frac{1}{2^m}\right\}\right) = 0 ~\mbox{and so} \\
&A_{m} = \left\{k \in \mathbb{N}: \mu(\{x \in \mathcal{D}: \rho(f_{k}(x),f(x)) \geq \frac{1}{m}\}) < \frac{1}{2^m}\right\} ~\mbox{is an infinite subset of}~ \mathbb{N}.
\end{align*}
We choose a strictly increasing sequence $\{n_{1} < n_{2} < n_{3} < \ldots\}$ of natural numbers such that $n_{m} \in A_{m}$ for all $m \in \mathbb{N}$.

For each $m \in \mathbb{N}$, let $E_{m} = \{x \in \mathcal{D}: \rho(f_{n_{m}}(x),f(x)) \geq \frac{1}{m}\}$. Then $\{E_{m}\}_{m\in\mathbb{N}}$ is a sequence of measurable subsets of $\mathcal{D}$ such that $\mu(E_{m}) < \frac{1}{2^m}$ for all $m \in \mathbb{N}$. Let
\begin{align*}
\mathcal{E} = \displaystyle{\limsup_{m \rightarrow \infty}} E_{m} = \bigcap^{\infty}_{n = 1} \bigcup^{\infty}_{m = n} E_{m}.
\end{align*}
Then for each $n \in \mathbb{N}$, we have $\mathcal{E} \subset \bigcup^{\infty}_{m = n} E_{m}$ and so $\mu(\mathcal{E}) \leq \sum_{m = n}^{\infty} \mu(E_{m}) \leq \sum_{m = n}^{\infty} \frac{1}{2^m} = \frac{1}{2^{n-1}}$. This gives $\mu(\mathcal{E}) = 0$.

Let $x \in \mathcal{D \setminus E}$. Then there exists $n_{x} \in \mathbb{N}$ such that
\begin{align*}
& x \notin E_{m}, ~\mbox{for all}~ m \geq n_{x} \\
\Rightarrow~ &\rho(f_{n_{m}}(x),f(x)) < \frac{1}{m}, ~\mbox{for all}~ m \geq n_{x}.
\end{align*}
Now let $\epsilon > 0$ be given. Then there exists $m_{o} \in \mathbb{N}$ such that $m_{o} \geq n_{x}$ and $1/m_{o} < \epsilon$. Then we have
\begin{align*}
& \rho(f_{n_{m}}(x),f(x)) < \frac{1}{m} \leq \frac{1}{m_{o}} < \epsilon, ~\mbox{for all}~ m \geq m_{o} \\
\Rightarrow~ & \displaystyle{\lim_{m \rightarrow \infty}} \rho(f_{n_{m}}(x),f(x)) = 0.
\end{align*}
Therefore, $f_{n_{m}} \longrightarrow f ~a.e.$ on $\mathcal{D}$.
\end{proof}


\section{\textbf{Statistical Egorov Theorem for sequences of metric space valued measurable functions}}

In \cite{Balcerzak} Balcerzak et al. presented the statistical version of Egorov theorem for a sequences of real valued measurable functions. Here we present the statistical version of Egorov theorem for a sequence of metric space valued measurable functions.

\begin{theorem}
Let $(\mathcal{D},\mathfrak{M},\mu)$ be a finite measure space. If $\{f_{n}\}_{n\in\mathbb{N}}$ statistically converges to $f$ almost everywhere on $\mathcal{D}$, then for any $\epsilon > 0$, there exists $\mathcal{A}_{\epsilon} \in \mathfrak{M}$, such that $\mu(\mathcal{A}_{\epsilon})< \epsilon$ and $\{f_{n}\}_{n\in\mathbb{N}}$ is equi-statistically convergent to $f$ on $\mathcal{D} \setminus \mathcal{A}_{\epsilon}$.
\end{theorem}

\begin{proof}
Since $f_{n} \stackrel{st}{\longrightarrow} f ~a.e.$, so there exists $E_{o} \in \mathfrak{M}$ $\mu(E_{o}) = 0$ and $st-\displaystyle{\lim_{n \rightarrow \infty}} \rho(f_{n}(x),f(x)) = 0$ for all $x \in \mathcal{D}\setminus E_{o} = \mathcal{D}^{'}$ (say).

Now for fixed $p, j \in \mathbb{N}$, let $\mathcal{A} = \left\{x \in \mathcal{D}^{'}: d_{j}\left(\left\{n \in \mathbb{N}: \rho(f_{n}(x),f(x)) \geq \frac{1}{p}\right\}\right) < \frac{1}{p} \right\}$ and for each $n \in \mathbb{N}$, let $A_{n} = \left\{x \in \mathcal{D}^{'}: \rho(f_{n}(x),f(x)) \geq \frac{1}{p}\right\}$.
Then $A_{n} \in \mathfrak{M}$ for each $n \in \mathbb{N} ~\mbox{and so}~ \chi_{A_{n}}: \mathcal{D} \rightarrow \mathbb{R}$ is measurable for each $n \in \mathbb{N}$.

Again for $x \in \mathcal{D}^{'}$,
\begin{align*}
x \in \mathcal{A} &\Leftrightarrow~ \frac{1}{j} ~Card\left(\left\{n \leq j: \rho(f_{n}(x),f(x)) \geq \frac{1}{p}\right\}\right) < \frac{1}{p} \\
&\Leftrightarrow~ \frac{1}{j} ~Card\left(\{n \leq j: x \in A_{n}\}\right) < \frac{1}{p} \\
&\Leftrightarrow~ \frac{1}{j} \sum_{n = 1}^{j} \chi_{A_{n}}(x) < \frac{1}{p}.
\end{align*}
Therefore, $\mathcal{A} = \left(\frac{1}{j} \sum_{n = 1}^{j} \chi_{A_{n}}\right)^{-1} \left(- \infty, \frac{1}{p}\right)$ and so $\mathcal{A} \in \mathfrak{M}$.

Let $p \in \mathbb{N}$ be fixed. For each $k \in \mathbb{N}$, let
\begin{align*}
\mathcal{A}_{p,k} = \bigcap^{\infty}_{j = k} \left\{x \in \mathcal{D}^{'}:d_{j}\left(\left\{n \in \mathbb{N}: \rho(f_{n}(x),f(x)) \geq \frac{1}{p}\right\}\right) < \frac{1}{p} \right\}.
\end{align*}
Then for each $k \in \mathbb{N}, ~\mathcal{A}_{p,k} \in \mathfrak{M}$ and $\mathcal{A}_{p,k} \subset \mathcal{A}_{p,k+1}$. Now let $x \in \mathcal{D}^{'}$. Then $f_{n}(x) \stackrel{st}{\longrightarrow} f(x)$, and so
\begin{align*}
&\displaystyle{\lim_{j \rightarrow \infty}}d_{j}\left(\left\{n \in \mathbb{N}: \rho(f_{n}(x),f(x)) \geq \frac{1}{p}\right\}\right) = 0 \\
&\Rightarrow~ \exists~ k_{o} \in \mathbb{N}: ~d_{j}\left(\left\{n \in \mathbb{N}: \rho(f_{n}(x),f(x)) \geq \frac{1}{p}\right\}\right) < \frac{1}{p}, ~\forall~ j \geq k_{o} \\
&\Rightarrow~ x \in \bigcap^{\infty}_{j = k_{o}} \left\{x \in \mathcal{D}^{'}:d_{j}\left(\left\{n \in \mathbb{N}: \rho(f_{n}(x),f(x)) \geq \frac{1}{p}\right\}\right) < \frac{1}{p} \right\} = \mathcal{A}_{p,k_{o}}.
\end{align*}
This implies, $\mathcal{D}^{'} = \bigcup^{\infty}_{k = 1}\mathcal{A}_{p,k} = \displaystyle{\lim_{k \rightarrow \infty}}\mathcal{A}_{p,k}$ and so $\mu(\mathcal{D}^{'})= \displaystyle{\lim_{k \rightarrow \infty}} \mu(\mathcal{A}_{p,k})$. Let $\epsilon > 0$ be given. Then for each $p \in \mathbb{N}$, there exists $k(p) \in \mathbb{N}$ such that $\mu(\mathcal{D}^{'} \setminus \mathcal{A}_{p,k(p)}) = \mu(\mathcal{D}^{'}) - \mu(\mathcal{A}_{p,k(p)}) < \frac{\epsilon}{2^{p+1}}$ and so
\begin{align*}
\Rightarrow~ &\sum_{p = 1}^{\infty} \mu(\mathcal{D}^{'} \setminus \mathcal{A}_{p,k(p)}) \leq \sum_{p = 1}^{\infty} \frac{\epsilon}{2^{p+1}} = \frac{\epsilon}{2} \\
\Rightarrow~ &\mu\left(\bigcup^{\infty}_{p=1} (\mathcal{D}^{'} \setminus \mathcal{A}_{p,k(p)})\right) < \epsilon 
\Rightarrow~ \mu\left(\mathcal{D}^{'} \setminus \bigcap^{\infty}_{p = 1} \mathcal{A}_{p,k(p)}\right) < \epsilon.
\end{align*}

Let $\mathcal{A}_{\epsilon} = E_{o} ~\bigcup~ \left(\mathcal{D}^{'} \setminus \bigcap^{\infty}_{p = 1} \mathcal{A}_{p,k(p)}\right)$. Then $\mu(\mathcal{A}_{\epsilon}) < \epsilon$ and $\mathcal{D} \setminus \mathcal{A}_{\epsilon} = \bigcap^{\infty}_{p = 1}\mathcal{A}_{p,k(p)}$. So if $x \in \mathcal{D} \setminus \mathcal{A}_{\epsilon}, ~\mbox{then}~ x \in \mathcal{A}_{p_{o},k(p_{o})}$ (for some $p_{o} \in \mathbb{N}$ with $\frac{1}{p_{o}} < \epsilon$) and so
\begin{align*}
&d_{j}\left(\left\{n \in \mathbb{N}: \rho(f_{n}(x),f(x)) \geq \epsilon \right\}\right) \\
\leq~ &d_{j}\left(\left\{n \in \mathbb{N}: \rho(f_{n}(x),f(x)) \geq \frac{1}{p_{o}} \right\}\right) < \frac{1}{p_{o}} < \epsilon, ~\mbox{for all}~ j \geq k(p_{o}).
\end{align*}
Therefore $\{\mathcal{F}_{j,\epsilon}\}_{j\in\mathbb{N}}$ is uniformly convergent to the zero function on $\mathcal{D} \setminus \mathcal{A}_{\epsilon}$ and so the sequence $\{f_{n}\}_{n\in\mathbb{N}}$ is equi-statistically convergent to $f$ on $\mathcal{D} \setminus \mathcal{A}_{\epsilon}$.
\end{proof}

The above result induces two new modes of convergence, namely ``almost equi-statistical" convergence and ``statistical almost uniform convergence".

\begin{definition}
A sequence $\{f_{n}\}_{n\in\mathbb{N}}$ is said to be almost equi-statistically convergent to $f$ on $\mathcal{D}$, if for each $\epsilon > 0$, there exists $\mathcal{A}_{\epsilon} \in \mathfrak{M}$ such that $\mu(\mathcal{A}_{\epsilon}) < \epsilon$ and $\{f_{n}\}_{n\in\mathbb{N}}$ is equi-statistically convergent to $f$ on $\mathcal{D} \setminus \mathcal{A}_{\epsilon}$ i.e. for each $\delta > 0$, the sequence of functions $\{\mathcal{F}_{j,\delta}\}_{j\in\mathbb{N}}$ is uniformly convergent to the zero function over $\mathcal{D} \setminus \mathcal{A}_{\epsilon}$. 

In this case, we write $f_{n} \longrightarrow f ~a.eq-st.$ on $\mathcal{D}$.
\end{definition}

\begin{definition}
A sequence $\{f_{n}\}_{n\in\mathbb{N}}$ is said to be statistically almost uniformly convergent to $f$ on $\mathcal{D}$ if for each $\epsilon > 0$, there exists $\mathcal{A}_{\epsilon} \in \mathfrak{M}$ such that $\mu(\mathcal{A}_{\epsilon}) < \epsilon$ and
\begin{align*}
d\left(\left\{n \in \mathbb{N}: \sup_{x \in \mathcal{D} \setminus \mathcal{A}_{\epsilon}} \rho(f_{n}(x),f(x)) \geq \delta\right\}\right) = 0, ~\forall~ \delta > 0
\end{align*}
In this case, we write $f_{n} \stackrel{st}{\rightrightarrows} f ~a.u.$ on $\mathcal{D}$.
\end{definition}

\begin{theorem}
If $f_{n} \stackrel{st}{\rightrightarrows} f ~a.u.$ on $\mathcal{D}$, then $f_{n} \longrightarrow f ~a.eq-st.$ on $\mathcal{D}$.
\end{theorem}

\begin{proof}
Let $\epsilon > 0$ be given. Then there exists $\mathcal{A}_{\epsilon} \in \mathfrak{M}$, such that $\mu(\mathcal{A}_{\epsilon})< \epsilon$ and 
\begin{align*}
d\left(\left\{n \in \mathbb{N}: \sup_{x \in \mathcal{D} \setminus \mathcal{A}_{\epsilon}} \rho(f_{n}(x),f(x)) \geq \frac{1}{p}\right\}\right) = 0, ~\mbox{for all}~ p \in \mathbb{N}.
\end{align*}
Let $p \in \mathbb{N}$ be fixed. For each $j \in \mathbb{N}$, let $\mathcal{F}_{j,1/p}: (\mathcal{D},\mathfrak{M},\mu) \rightarrow \mathbb{R}$ be defined by
\begin{align*}
\mathcal{F}_{j,1/p}(x) = d_{j}\left(\left\{n \in \mathbb{N}: \rho(f_{n}(x),f(x)) \geq \frac{1}{p}\right\}\right), ~x \in \mathcal{D}.
\end{align*}
Then for each $x \in \mathcal{D} \setminus \mathcal{A}_{\epsilon}$, 
\begin{align*}
\left\{n \in \mathbb{N}: \rho(f_{n}(x),f(x)) \geq \frac{1}{p}\right\} \subset \left\{n \in \mathbb{N}: \sup_{x \in \mathcal{D} \setminus \mathcal{A}_{\epsilon}} \rho(f_{n}(x),f(x)) \geq \frac{1}{p}\right\}.
\end{align*}
Let $\sigma > 0$ be given. Then there exists $j_{o} \in \mathbb{N}$, such that
\begin{align*}
&d_{j}\left(\left\{n \in \mathbb{N}: \sup_{x \in \mathcal{D} \setminus \mathcal{A}_{\epsilon}} \rho(f_{n}(x),f(x)) \geq \frac{1}{p}\right\}\right) < \sigma, ~\forall~ j \geq j_{o} \\
\Rightarrow~ &\mbox{for all}~ x \in \mathcal{D} \setminus \mathcal{A}_{\epsilon}, ~d_{j}\left(\left\{n \in \mathbb{N}: \rho(f_{n}(x),f(x)) \geq \frac{1}{p}\right\}\right) < \sigma, ~\forall~ j \geq j_{o}.
\end{align*}
Therefore, the sequence $\{\mathcal{F}_{j,1/p}\}_{j\in\mathbb{N}}$ is uniformly convergent to the zero function over $\mathcal{D} \setminus \mathcal{A}_{\epsilon}$. Since $p \in \mathbb{N}$ is arbitrary, so the sequence $\{f_{n}\}_{n\in\mathbb{N}}$ is equi-statistically convergent to the function $f$ on $\mathcal{D} \setminus \mathcal{A}_{\epsilon}$. Therefore, $f_{n} \longrightarrow f ~a.eq-st.$ on $\mathcal{D}$. 
\end{proof}

\begin{theorem}
If $f_{n} \longrightarrow f ~a. eq-st.$ on $\mathcal{D}$, then $f_{n} \stackrel{st}{\rightarrow} f ~a.e.$ on $\mathcal{D}$.
\end{theorem}

\begin{proof}
Let $\epsilon > 0$ be given and $p \in \mathbb{N}$ be fixed. Since $f_{n} \longrightarrow f ~a.eq-st.$ on $\mathcal{D}$, so for each $m \in \mathbb{N}$, there exists $E_{m} \in \mathfrak{M}$, such that $\mu(E_{m}) < \frac{1}{p.2^{m+1}}$ and the sequence  $\{\mathcal{F}_{j,\frac{\epsilon}{2^{m}}}\}_{j\in\mathbb{N}}$ is uniformly convergent to the zero function on $\mathcal{D} \setminus E_{m}$.

Let $E = \bigcup^{\infty}_{m=1} E_{m}$. Then $\mu(E) \leq \displaystyle{\sum_{m = 1}^{\infty}} \mu(E_{m}) \leq \displaystyle{\sum_{m = 1}^{\infty}}\frac{1}{p.2^{m+1}} < \frac{1}{p}$. Since this holds for all $p \in \mathbb{N}$, so $\mu(E) = 0$. 

\bigskip
Let $x \in \mathcal{D} \setminus E = \bigcap^{\infty}_{m = 1} (\mathcal{D} \setminus E_{m})$. Then for all $m \in \mathbb{N}$, we have
\begin{align*}
&\displaystyle{\lim_{j \rightarrow \infty}} d_{j}\left(\left\{n \in \mathbb{N}: \rho(f_{n}(x),f(x)) \geq \frac{\epsilon}{2^m}\right\}\right) = 0 \\
\Rightarrow~& d\left(\left\{n \in \mathbb{N}: \rho(f_{n}(x),f(x)) \geq \epsilon\right\}\right) 
\leq \displaystyle{\lim_{j \rightarrow \infty}} d_{j}\left(\left\{n \in \mathbb{N}: \rho(f_{n}(x),f(x)) \geq \frac{\epsilon}{2^m}\right\}\right) = 0 \\
\Rightarrow~& st-\displaystyle{\lim_{n \rightarrow \infty}} \rho(f_{n}(x),f(x)) = 0.
\end{align*}
Since, $x \in \mathcal{D} \setminus E$ is arbitrary, so $f_{n} \stackrel{st}{\longrightarrow} f ~a.e$ on $\mathcal{D}$.
\end{proof}

\bigskip
\noindent
\begin{acknowledgement}
The second author is grateful to the University Grants Commission, India for financial support under UGC-SRF scheme during the preparation of this paper.
\end{acknowledgement}

\end{document}